\documentclass[a4paper,11pt, twoside]{amsart}

\usepackage{amsmath,amsfonts,amsthm,amsopn,xcolor,amssymb,enumitem}
\usepackage{palatino}
\usepackage[colorinlistoftodos]{todonotes}

\usepackage[colorlinks=true,urlcolor=blue,citecolor=red,linkcolor=blue,
linktocpage,pdfpagelabels,bookmarksnumbered,bookmarksopen]{hyperref}
\hypersetup{urlcolor=blue, citecolor=red, linkcolor=blue}

\usepackage{bm}
\usepackage{mathtools}

\usepackage[italian,english]{babel}
\usepackage[left=2.61cm,right=2.61cm,top=2.72cm,bottom=2.72cm]{geometry}

\newcommand{\eps}{\varepsilon}
\newcommand{\C}{\mathbb{C}}
\newcommand{\R}{\mathbb{R}}

\newcommand{\RN}{{\mathbb{R}^N}}

\newcommand{\RT}{{\mathbb{R}^3}}

\renewcommand{\le}{\leqslant}
\renewcommand{\ge}{\geqslant}
\renewcommand{\a }{\alpha }

\newcommand{\g }{\gamma }

\renewcommand{\l }{\lambda}

\newcommand{\n }{\nabla }

\newcommand{\G}{\Gamma}
\renewcommand{\S}{\Sigma}

\newcommand{\A}{\mathcal{A}}

\newcommand{\Ha}{H^1_\a(\RN)}

\renewcommand{\Hat}{H^1_\a(\RT)}
\newcommand{\Hal}{H^1_{\a ,\l}}
\newcommand{\Har}{H^1_{\a ,{\rm rad}}(\RN)}

\newcommand{\Hart}{H^1_{\a ,{\rm rad}}(\RT)}
\newcommand{\HT}{H^1(\RT)}

\renewcommand{\P}{\mathcal{P}}

\newcommand{\cg}{\mathcal{G}}

\renewcommand{\S}{\mathcal{S}}
\newcommand{\N}{\mathbb{N}}

\renewcommand{\C}{\mathbb{C}}
\newcommand{\re}{\operatorname{Re}}

\newcommand{\irt }{\int_{\RT}}

\def\bbm[#1]{\mbox{\boldmath $#1$}}
\newcommand{\beq }{\begin{equation}}
\newcommand{\eeq }{\end{equation}}

\newcommand{\weakto}{\rightharpoonup}
\newcommand{\CS}{\mathcal{S}_{\rm rad}}

\newcommand{\dis}{\displaystyle}

\newcommand{\gl}{\mathcal{G}_{\lambda}}

\newcommand{\Q}{\mathcal{Q}}
\newcommand{\lag}{\langle}
\newcommand{\rag}{\rangle}

\newcommand{\ef}{\eqref}
\newcommand{\lr}[1]{\langle#1\rangle}

\makeatletter
\providecommand\@dotsep{5}
\def\listtodoname{List of Todos}
\def\listoftodos{\@starttoc{tdo}\listtodoname}
\makeatother

\newtheorem{theorem}{Theorem}[section]
\newtheorem{lemma}[theorem]{Lemma}
\newtheorem{remark}[theorem]{Remark}
\newtheorem{proposition}[theorem]{Proposition}

\numberwithin{equation}{section}

\allowdisplaybreaks

\title
[
GSS with point interaction
]
{
Ground state solutions of nonlinear Schr\"odinger equations with point interaction
under the effect of general nonlinearities
}

\author[A. Pomponio]{Alessio Pomponio}
\author[T. Watanabe]{Tatsuya Watanabe}

\address[A. Pomponio]{\newline\indent
Dipartimento di Meccanica, Matematica e Management
\newline\indent 
Politecnico di Bari
\newline\indent
Via Orabona 4,  70125  Bari, Italy}
\email{alessio.pomponio@poliba.it}
\address[T. Watanabe]{\newline\indent 
Department of Mathematics, 
\newline\indent 
Faculty of Science, Kyoto Sangyo University,
\newline\indent
Motoyama, Kamigamo, Kita-ku, Kyoto-City, 603-8555, Japan}
\email{tatsuw@cc.kyoto-su.ac.jp}
\thanks{}

\date{}

\begin{document}

\begin{abstract} 
This paper is devoted to the study of the nonlinear Schr\"odinger equation
with a repulsive point interaction at the origin in 3D.
We are interested in the existence of ground state solutions
for nonlinearities of Berestycki-Lions type.
By considering the minimization on the Pohozaev type set
and by establishing a new energy inequality,
we are able to obtain the existence of a ground state solution.
Some qualitative properties of ground state solutions are also investigated. 
\end{abstract}

\maketitle

\section{Introduction}
The Schr\"odinger equation with point interaction arises 
in various areas of mathematical physics, such as condensed matter physics 
and quantum mechanics \cite{AGHH1, AGHH2, AH, SM, SCMS}.
In particular, the nonlinear Schr\"odinger equation with point interaction 
is known as an effective model for describing Bose-Einstein condensates 
in the presence of defects or impurities.

Mathematically, there has been extensive previous research on the 1D 
nonlinear Schr\"odinger equation with point interaction, 
and not only the existence of solutions but also the stability of standing waves is established;
see e.g. \cite{ABNR, BBDT, FJ, FOO, KO} and references therein.
For the linear Schr\"odinger equation with point interaction in high dimensions, 
the structure of the spectrum has long been studied, 
and the theory is well-developed \cite{AGH, AGHH2}.
On one hand, research on the nonlinear Schr\"odinger equation 
involving point interaction in high dimensions has only recently begun, 
starting with \cite{ABCT2, ABCT3, FGI}.
Subsequent studies have investigated various topics,
including the (in)stability of standing waves, blow-up phenomena,
and the extension to systems; see \cite{ABCT4, DZ, FN, Fu, GC, IP, OP, Pau1, Pau2, Ten}.
However, all these works are restricted to power-type nonlinearities.
On the other hand, for nonlinear scalar field equations without point interaction, 
the celebrated result of Berestycki and Lions \cite{BL} 
provides almost optimal assumptions on the nonlinearity 
guaranteeing the existence of nontrivial and ground state solutions. 
It is therefore natural to ask whether analogous results remain valid 
in the presence of point interaction.
The main purpose of this paper is to answer this question.

In this paper, we consider the following 
nonlinear (singular) elliptic problem:
\begin{equation} \label{eq:delta} 
\begin{cases}
-\Delta u +\a\delta_0u= g(u) & \hbox{  in }\RN, \\
u(x)\to 0& \hbox{ as }|x|\to +\infty,
\end{cases}
\end{equation}
where $\delta_0$ is the delta function supported at the origin, 
$N= 2, 3$ and $\a \in \R$. 
The formulation \ef{eq:delta} is formal
since the delta interaction is not
a small perturbation of $-\Delta$ in general.
A rigorous formulation is given through the self-adjoint extension
of the operator $-\Delta|_{C_0^{\infty}(\R^N \setminus \{0 \})}$,
and it is known that there exists a family $\{ - \Delta_{\alpha} \}_{\alpha \in \R}$
of self-adjoint operators which realize all point perturbations of $-\Delta$;
see \cite{AGHH2}.
Then the domain of $-\Delta_{\alpha}$ is characterized by
\begin{align*}
D(-\Delta_\a) &:=
\big\{ u\in L^2(\RN): \text{there exist} \ q=q(u) \in \C \text{ and }\l >0\text{ s.t. } \\
&\qquad \qquad
\phi_\l:=u-q(u)\cg_\l\in H^2(\RN) \text{ and }\phi_\l(0)=(\a +\xi_\l)q(u) \big\},
\end{align*}
where $\cg_\l$ is the Green's function of $-\Delta +\l$ on $\R^N$, 
\begin{equation}\label{xi}
\xi_\l:=
\begin{cases}
\dis \frac{\sqrt{\l}}{4\pi} &\ (N=3), \\ \smallskip
\dis \frac{\log\left(\frac{\sqrt{\l}}{2}\right)+\g}{2\pi} &\  (N=2),
\end{cases}
\end{equation}
and $\g $ is the Euler-Mascheroni constant.
Moreover the action is given by
\begin{equation*}
-\Delta_\a u:= -\Delta \phi_\l - q(u) \l \cg_\l, \quad \text{for all } u\in D(-\Delta_\a).
\end{equation*}
%It is also known that $\sigma_{ess}(-\Delta_{\alpha})=[0,\infty)$.
When $N=2$, or $N=3$ and $\alpha<0$, 
$-\Delta_{\alpha}$ has exactly one negative point spectrum $-\omega_{\alpha}$
which is explicitly written as
\begin{equation}\label{omega-al}
\omega_\a:=\begin{cases}
4e^{-4\pi \a -2\g } &\ \text{for }N=2 \ \text{and} \ \a \in \R, \\
(4\pi \a)^2 &\  \text{for }N=3 \ \text{and} \ \a <0,
\end{cases}
\end{equation}
while $-\Delta_{\alpha}$ has no point spectrum if $N=3$ and $\alpha \ge 0$.
For convenience, we put 
$\omega_{\alpha}:=0$ when $N=3$ and $\alpha \ge 0$.
By the definition of $\xi_\l$ in \ef{xi}, 
we find that $\alpha + \xi_\l >0$ for any $\l > \omega_{\alpha}$.
Under these preparations, \ef{eq:delta} can be reformulated as follows:
\begin{equation} \label{eq} 
\begin{cases}
-\Delta \phi_\l - \l q(u) \gl = g(u) & \hbox{  in }\RN, \\
u\in D(-\Delta_\a).
\end{cases}
\end{equation}
It is important to mention that, letting $\alpha \to \infty$ formally, 
\ef{eq} is reduced to the (regular) scalar field equation:
\begin{equation} \label{BL}
-\Delta u = g(u) \qquad \text{in} \ \R^N,
\end{equation}
where an almost optimal conditions on $g$ for the existence 
of ground state solutions has been obtained in \cite{BGK, BL}.

A function $u \in D(-\Delta_{\alpha})$ consists of a \textit{regular part} $\phi_\l$,
on which $-\Delta_{\alpha}$ acts as the standard Laplacian, 
and a \textit{singular part} $q(u) \gl$,
on which $-\Delta_{\alpha}$ acts as the multiplication by $-\l$.
These two components are coupled by the boundary condition 
$\phi_\l(0)= (\alpha + \xi_\l)q(u)$.
The strength $q=q(u)$ is said to be a \textit{charge} of $u$.
In particular, we have 
\[
\lr{-\Delta_\a u,u}
= \|\n \phi_\l\|_2^2+\l \|\phi_\l \|_2^2 - \lambda \| u\|_2^2
+(\a +\xi_\l)|q(u)|^2.
\]
It is known that the value of 
$\lr{-\Delta_\a u,u}$ and $q(u)$ are independent of the choice of $\l$,
implying that $\l$ is a free parameter.
From a variational perspective,
the treatment of the term $-\l \| u \|_2^2$ gives rise to difficulties.

The existence of a ground state solution of \ef{eq}
for the case $g(s)= - \omega s +|s|^{p-2}s$ 
has been obtained in \cite{ABCT2, ABCT3, FGI, IP}.
But their proof heavily relies on the characterization of the ground state solution
as a minimizer of the Nehari manifold.
Especially if $g(s)= - \omega s +|s|^{p-2}s$,
we take $\l = \omega$ so that $-\l \| u \|_2^2$ can be eliminated. 
In the previous paper \cite{PW3}, 
it was shown that \ef{eq} has a nontrivial solution for general $g$.
Particularly when $N=3$ and $\alpha>0$ (repulsive case), by applying the mountain pass theorem
and adapting a technique of adding one dimensional space \cite{CT, HIT, jj},
the existence of a nontrivial solution of \ef{eq} has been obtained for 
nonlinearities of Berestycki-Lions type; see (g1)-(g4) below.
When $N=2$, or $N=3$ and $\alpha<0$ (attractive), for the existence of a 
nontrivial solution of mountain pass type,
the Ambrosetti-Rabinowitz growth condition was imposed.
In any case, we just know the existence of a nontrivial solution of \ef{eq} for general $g$,
where the minimization on the Nehari manifold does not work.

As mentioned above, the problem \ef{eq} for the case $\alpha>0$ 
can be seen as a singular version of \ef{BL}.
This naturally leads to the following question.

\medskip \noindent
\textbf{Question}: Can we obtain a ground state solution of \ef{eq}
for nonlinearities of Berestycki-Lions type when $N=3$ and $\alpha>0$?

\medskip
Our purpose of this paper is to answer this question.
Especially, we aim to obtain the existence of a ground state solution of \ef{eq}
\textit{without using the Nehari manifold},
which enables us extend previous results for a wide class of nonlinearities.
Hereafter, we restrict on the case $N=3$ and $\alpha>0$.
2D problem will be discussed in the end of this paper.

\medskip
To state our main theorems, let us define 
the energy space associated with \ef{eq} by 
\begin{equation*}
\Hat \!:=\!
\left\{ u\!\in\! L^2(\R^3)\!:\! \text{there exist } q=q(u)\! \in \!\C \text{ and }\l >0\text{ s.t. } 
\phi_\l:=u-q(u) \cg_\l\!\in \! H^1(\R^3) \right\}\!.
\end{equation*}
For any $\l> 0$, we define the ($\l$-dependent) quadratic form by
\begin{equation*}
\lr{(-\Delta_\a+\l )u,u}=\|\n \phi_\l\|_2^2+\l \|\phi_\l \|_2^2
+(\a +\xi_\l)|q(u)|^2,
\end{equation*}
for $u=\phi_\l+q(u)\cg_\l \in \Hat$.
Here $\langle \cdot, \cdot \rangle$ denotes the standard $L^2$-inner product.
We also put
\begin{equation} \label{norm}
\|u\|_{\Hal}^2:=\lr{(-\Delta_\a+\l )u,u}
= \|\n \phi_\l\|_2^2+\l \|\phi_\l \|_2^2 
+(\a +\xi_\l)|q(u)|^2.
\end{equation}
Clearly if $q(u)=0$, then $\|u\|_{\Hal}$ coincides with 
the norm $\|  u \|_{H^1}$.
Moreover it also holds that
\begin{equation} \label{equiv}
\| u\|_{H^1_{\alpha,\lambda_1}} \sim \| u \|_{H^1_{\alpha,\l_2}}
\quad \text{for} \ 0 <\l_1 < \l_2.
\end{equation}

On the nonlinearity $g$, we require that
\begin{enumerate} [label=(g\arabic{*}),ref=g\arabic{*}]
\item \label{g1} $g\in C(\R,\R)$ and $g$ is odd;
\item \label{g2} there exists $\omega \in (0, +\infty)$ such that
$$ 
-\infty <\liminf_{s\to 0} \frac{g(s)}{s} 
\le \limsup_{s \to 0} \frac{g(s)}{s} =-\omega;
$$
\item \label{g3} it holds that
\begin{equation*} 
\displaystyle -\infty < \lim_{s \to +\infty}
\frac{g(s)}{s^{p-1}} \le 0 \quad\text{for some } 2<p<3;
\end{equation*}
\item \label{g4} there exists $\zeta>0$ such that $G(\zeta) >0$,
where $G(s)=\int_0^{s} g(\tau) \,d\tau $. 
\end{enumerate}
We extend $g$ and $G$ to the complex plane by setting, by an abuse of notation,
\[
g(u)= g(|u|) \frac{u}{|u|} \quad \text{and} \quad G(u)=G(|u|),
\qquad \text{for} \ u \in \C, u \ne 0.
\]
Then $g$ is gauge invariant, i.e. $g(e^{i \theta} s) = e^{i \theta} g(s)$,
for $\theta \in \R$ and $s \in \R$.
We emphasize that assumptions (\ref{g1})-(\ref{g4}) cover a wide class of nonlinearities,
including \textit{double power} nonlinearity 
$g(s) = -\omega s - |s|^{p_1-2}s + |s|^{p_2-2}s$ or
$g(s) = -\omega s + \mu |s|^{p_1-2}s \pm |s|^{p_2-2}s$ with $2<p_1<p_2<3$ 
and suitable $\mu>0$,
and superlinear nonlinearity $g(s)= - \omega s + |s|^{p-2}s \log ( |s| +1)$ 
with $2<p<3$. 
The restriction on $p$ in (\ref{g3}) comes from the fact that 
$\gl \in L^p(\R^3)$ if and only if $1 \le p <3$; see Proposition \ref{prop:2.1}.

We define the energy function $I: \Hat \to \R$ by
\begin{align*}
I(u)&:= \frac 12\lr{-\Delta_\a u,u} - \irt G(u) \,dx
\\
&\ = \frac 12\|\n \phi_\l\|_2^2+\frac \l 2\|\phi_\l \|_2^2-\frac \l 2\|u\|_2^2
+\frac 12(\a +\xi_\l)|q(u)|^2 - \irt G(u) \,dx,
\end{align*}
for $\lambda >0$ and $u=\phi_\l+q(u)\cg_\l\in \Hat$.
Notably, the value of $I$ is independent of the choice of $\l$,
which is a fundamental property in our analysis.
In \cite[Theorem 1.3]{PW3}, the following result has been proved.

\begin{theorem} \cite[Theorem 1.3]{PW3} \label{main}
Assume \eqref{g1}--\eqref{g4} and $\a>0$. 
Then there exists a nontrivial weak solution $u_0 = \phi_\l+q(u_0)\cg_\l
\in \Hat$ of \ef{eq} with $q(u_0)>0$.
\end{theorem}

We are interested in the existence of a \textit{ground state solution} of \ef{eq},
that is, a solution of \ef{eq} having least energy among all nontrivial solutions.
More precisely, let us define 
by $\S$ the set of nontrivial solutions of \eqref{eq}, namely
\begin{equation}\label{def:S}
\S:=\{ u\in \Hat \setminus \{0\} \ : \ I'(u)=0\}.
\end{equation}
We also denote by $m$ the ground state energy level among nontrivial solutions,
that is,
\begin{equation}\label{def:m}
m := \inf_{u \in \S} I(u).
\end{equation}
Our next result is concerned with the existence of a \textit{radial} ground state solution of \ef{eq}. 
For this purpose, we denote by $\CS$ 
the set of nontrivial radial solutions of \eqref{eq}:
\[
\CS:=\{ u\in \Hart \setminus \{0\} \ : \ I'(u)=0\},
\]
and by $m_{\rm rad}$ the ground state energy level among radial solutions:
\[
m_{\rm rad} := \inf_{u \in \CS} I(u),
\]
where we set
\begin{equation*}
\Har := \{u\in \Hat: u \text{ radially symmetric}\}.
\end{equation*} 
Then we have the following result.

\begin{theorem} \label{thm:1.2}
Assume \ef{g1}-\ef{g4} and $\a>0$.
Then there exists a radial ground state solution $u_0 \in \Hart$ of \ef{eq},
namely $u_0$ satisfies
\[
I(u_0) = m_{\rm rad} = \min_{u \in \CS} I(u).
\]
\end{theorem}

To obtain the existence of a ground state solution 
\textit{without imposing radial symmetry a priori},
we need the following stronger assumption:

\begin{enumerate} [label=(g\arabic{*}),ref=g\arabic{*}]
\setcounter{enumi}{4}
\item\label{g5} 
$g(s) \ge -\omega s$ for $s \ge 0$ and 
$g(s)+\omega s$ is non-decreasing for $s>0$.
\end{enumerate}
As we will see in Section below, 
the assumption (\ref{g5}) enables us to apply the coupled rearrangement 
inequality due to \cite{AL}.
It is clear that if $g(s)=-\omega s + |s|^{p-2}s$ or 
$g(s)= - \omega s + |s|^{p_1-2}s +|s|^{p_2-2}s$, then (\ref{g5}) holds.
Under this setting, we are able to obtain the following theorem,
which is the main result of this paper.

\begin{theorem} \label{thm:1.3}
Assume \eqref{g1}-\eqref{g5}  and $\a>0$.
Then there exists a ground state solution $u_0 \in H^1_{\alpha}(\R^3)$ of \ef{eq},
namely $u_0$ satisfies
\[
I(u_0) = m = \min_{u \in \S} I(u).
\] 
Moreover,
any ground state solution of \ef{eq} is positive and radially
symmetric up to phase shift.
\end{theorem}

\medskip
Here we briefly explain the main ideas behind the proof of Theorems \ref{thm:1.2} and \ref{thm:1.3}.
First, Theorem \ref{thm:1.2} is a continuation of Theorem \ref{main},
and can be shown by considering the minimization on $\S_{\rm rad}$ directly.
We will observe in Section 3 that $I(u) \ge 0$ on $\S_{\rm rad}$ and hence $m_{\rm rad}$ is well-defined.
By applying a compactness argument in \cite[Lemma 5.5]{PW3}, we are able to obtain 
the existence of a radial ground state solution.

In order to establish the existence of a ground state solution,
we need to adopt another approach compared to \cite{ABCT2, ABCT3, FGI, IP},
because the minimization on the Nehari manifold does not work
in our setting.
For this purpose, we prove that 
\begin{equation} \label{eq:3}
m=b,
\end{equation}
where
\begin{align}\label{def:b}
b &:= \min_{u \in \P} I(u),
\end{align}
with
\begin{equation}\label{def:P}
\P: = \{ u \in \Hat \setminus \{ 0\} \ : \ u
\ \hbox{satisfies the Pohozaev identity for \ef{eq}} \}.
\end{equation}
For the regular problem \ef{BL}, we can prove \ef{eq:3} by adapting
the scaling $\theta \mapsto u(\cdot/\theta)$
and using the variational characterization:
\begin{equation} \label{eq:4}
m = \inf \left\{ \irt |\n u|^2 \,dx \ : \ \irt G(u) \,dx =1 \right\}. 
\end{equation} 
See \cite{JT} for the proof.
Once we could have the variational characterization \ef{eq:3} in hand, 
one can argue as in \cite{AW, PW2}.
Indeed (\ref{g5}) enables us to apply the coupled rearrangement inequality 
\cite{AL} and the Polya-Szeg\"o inequality 
to prove that minimizing sequences for $b$ 
can be assumed to be radially symmetric.

In order to prove the attainability of $b$, we need to establish the 
boundedness of minimizing sequences, 
which is equivalent to proving the boundedness of Palais-Smale-Pohozaev sequences.
In \cite{PW3}, this was carried out by applying blow-up type arguments twice.
Our method takes a different approach.
Indeed, we first introduce another quadratic form $\A$ on $\Hat$ which is 
positive definite and independent of $\l$; see Lemma \ref{lem:2.4}.
Then by using a Gagliardo-Nirenberg type inequality on $\Hat$, 
we are able to prove the following key estimate:
\begin{equation} \label{eq:1.10}
\|u\|_{\Hal}^2
\le6I(u)+C \l I(u)^3
\quad \text{for any} \ u\in\mathcal P,
\end{equation}
which gives the boundedness of minimizing sequences for $b$.
To the best of the author's knowledge, the inequality \ef{eq:1.10} is new.
We also note that 
\[
I(u) = \frac{1}{3} \lr{ -\Delta_\a u,u} - \frac{\alpha}{6} |q(u)|^2 \qquad \text{for} \ u \in \P, 
\]
which yields that choosing $\l = \omega$ is of no help when we consider the minimization on the Pohozaev set.

\medskip
This paper is organized as follows.
In Section 2, we prepare several basic tools,
including some properties of the Green function,
detailed information of the decomposition of $u \in \Ha$
and the variational formulation of \ef{eq}.
We also introduce a positive quadratic form $\A$, which plays a fundamental role 
in this paper.
Section 3 is devoted to study the existence of a radial ground state solution of \ef{eq}.
In Section 4, we establish the existence of a ground state solution
of \ef{eq} and qualitative properties of ground state solutions.
Finally in Section 5, we discuss on the 2D problem.

\section{Preliminaries}

\subsection{Functional setting} \ 

First we recall some basic properties of the Green function $\gl$
of $-\Delta \gl + \l \gl = \delta_0$ on $\R^3$,
which is explicitly written as
\begin{equation*} \label{green}
\gl(x)= \mathcal{F}^{-1} \left( \frac{1}{|\xi|^2+\lambda} \right)
= \dfrac{e^{-\sqrt{\lambda}|x|}}{4\pi |x|}, 
\end{equation*}
where $\mathcal{F}^{-1} $ is the inverse of the Fourier transform.

\begin{proposition}[\cite{PW3}] \label{prop:2.1}
Suppose that $\lambda >0$.
Then the following properties hold.

\begin{enumerate} [label=(\roman{*}),ref=\roman{*}]

\item \label{2.1-1}
$\gl \in L^{p}(\Omega) \cap L^{\infty}(\Omega)$
for any $\Omega \subset \R^3 \setminus \{0 \}$ and $p \ge 1$. 

\item \label{2.1-2}
$\gl \in L^p(\mathbb{R}^3)$ for 
$1 \le p <3$.

\item \label{2.1-4}
$\gl (x/t) =t \mathcal{G}_{\lambda/t^2}(x)$, 
for $t>0$ and $x \ne 0$. 

\item \label{2.1-5}
$\l \| \gl \|_2^2 = \frac{\xi_{\l}}{2}$.

\end{enumerate}

\end{proposition}

Next we investigate the decomposition of $u \in \Hat$ in detail.

\begin{lemma}[\cite{PW3}] \label{lem:2.2}
Let $u \in \Hat$. Then $q(u)$ does not depend on the choice of $\l\in \R$ 
and so it is determined uniquely.
\end{lemma}

\begin{lemma}[\cite{PW3}] \label{lem:2.3}
Let $\l>0$, $u$, $v \in \Hat$ be given and $t>0$. Then the followings hold:
\begin{align}
q( u + tv ) &= q(u) + t q(v), \label{2.4-1} \\
q \big( u (\cdot/{t} ) \big) &= t q(u). \label{2.4-2} 
\end{align}
\end{lemma}

Proposition \ref{prop:2.1}-\ef{2.1-4} and the uniqueness of $q(u)$ yield that,
under the transformation $x \to x/t$,
we have $\l \to \l/t^2$ and $q \to t q$.
From \ef{2.4-2} and by the definition of $\xi_\l$ in \ef{xi}, we also find that
\begin{align} \label{2.2}
I \big( u ( \cdot/t ) \big) 
&= \frac{1}{2} \|\nabla \phi_\l ( \cdot/t ) \|_{2}^2
+\frac{\lambda}{2t^2} \big( \|\phi_\l ( \cdot/t ) \|_{2}^2
-\|u ( \cdot/t ) \|_{2}^2\big) \notag + \frac{1}{2} 
\left(\alpha+\xi_{\lambda / t^2}\right)\left| t q(u)\right|^2 \notag \\
&\qquad\qquad -\int_{\mathbb{R}^3} G \big( u ( \cdot/t ) \big) \,d x \notag \\
&= \frac{t}{2} \|\nabla \phi_\l \|_{2}^2
+ \frac{\lambda t}{2} \big(\|\phi_\l \|_{2}^2-\|u\|_{2}^2\big) 
+ \frac{t^2}{2} \left(\alpha+\frac{\xi_{\l}}{t} \right) |q(u)|^2 
-t^3 \!\int_{\mathbb{R}^3} \!G(u) \,d x.
\end{align}
Thus one obtains
\begin{equation} \label{eq:2.3}
\frac{d}{dt} I \big( u \left( \cdot/t \right) \big) \big|_{t=1}
=  \frac{1}{2} \|\nabla \phi_\l \|_{2}^2
+ \frac{\lambda}{2} \big(\|\phi_\l \|_{2}^2-\|u\|_{2}^2\big) 
+ \frac{1}{2} \xi_\l |q(u)|^2 + \alpha |q(u)|^2  
- 3\!\int_{\mathbb{R}^3} \!G(u) \,d x.
\end{equation}

\subsection{Some important estimates} \ 

In this subsection, we prepare another quadratic form $\A: \Hat \to \R$ 
associated with \ef{eq}
and a related Gagliardo-Nirenberg type inequality. 

\begin{lemma} \label{lem:2.4}
Let us define
\begin{equation}
\A(u):=\langle -\Delta_{\alpha}u,u\rangle-\alpha|q(u)|^2
=\|\n\phi_\lambda\|_2^2
+\lambda\bigl(\| \phi_\lambda\|_2^2-\|u\|_2^2\bigr)
+\xi_\lambda|q(u)|^2.
\label{eq:A}
\end{equation}
Then the value of $\A(u)$ is independent of $\lambda$ and strictly positive 
for $u\in \Hat\setminus\{0\}$.
\end{lemma}

\begin{proof}
First, we observe that the value of $\A(u)$ is independent of the choice of $\l$, 
because $\langle -\Delta_{\alpha} u, u \rangle$ and $q(u)$ do not depend on $\l$.

If $q(u)=0$, then $\A(u)=\|\nabla u\|_2^2>0$. 
When $q(u)\neq0$, arguing as in \cite{ABCT3}, we choose
\begin{equation}
\lambda_u=\frac{|q(u)|^4}{64\pi^2\|u\|_2^4}.
\label{eq:lu}
\end{equation}
Substitution into \eqref{eq:A} gives
\begin{equation}
\A(u)=\|\nabla \phi_{\lambda_u}\|_2^2
+\frac{|q(u)|^4\| \phi_{\lambda_u}\|_2^2}{64\pi^2\|u\|_2^4}
+\frac{|q(u)|^4}{64\pi^2\|u\|_2^2}>0,
\label{eq:A-positive}
\end{equation}
which shows the strict positivity of $\A(u)$ for $u \in \Hat \setminus \{ 0 \}$.
\end{proof}

By \ef{2.4-1} and Lemma \ref{lem:2.4}, we have the following result.

\begin{lemma} \label{inner}
For any $\l >0$, $u = \phi_\l + q(u) \gl$ and $v = \psi_\l + q(v) \gl \in \Hat$,
let us define $\Q: \Hat \times \Hat \to \C$ by
\[
\Q (u,v) := \lag \nabla \phi_\l, \nabla \psi_\l \rag
+ \l \lag \phi_\l, \psi_\l \rag - \l \lag u,v \rag
+ \xi_\l q(u) \overline{q(v)}.
\]
Then $\Q$ satisfies the axioms of inner product.
Especially, $\A(u)^{\frac{1}{2}} = \sqrt{\Q(u,u)}$ defines 
a norm on $\Hat$ and $\A$ is weakly lower semi-continuous.
\end{lemma}

We note that Lemma \ref{inner} holds even if $\alpha <0$.
Next we provide a Gagliardo-Nirenberg type inequality, 
which is similar as been obtained in \cite[Proposition 2.1]{ABCT3}. 

\begin{lemma} \label{lem:2.5}
For every $2<p<3$, there exists $C_p>0$ independent of $\l>0$ such that
\begin{equation}
\|u\|_p^p\le C_p \A(u)^{\frac{3(p-2)}4} \|u\|_2^{\frac{6-p}2},
\label{eq:GN}
\end{equation}
for every $u\in \Hat\setminus\{0\}$.
\end{lemma}

\begin{proof}
If $q(u)=0$, \ef{eq:GN} is the standard three-dimensional Gagliardo--Nirenberg inequality. 
We suppose that $q(u)\neq0$.
It is known that the Green function $\gl$ satisfies
\[
\|\gl\|_2^2=\frac{1}{8\pi\sqrt{\lambda}}
\qquad \text{and} \qquad 
\|\gl\|_p^p=\|\cg_1\|_p^p\lambda^{\frac{p-3}{2}}
\quad \text{for every} \ \l >0,
\]
see \cite[(12)]{ABCT3}. 
In particular, using \ef{eq:lu}, we obtain
$|q(u)|\|\cg_{\lambda_u}\|_2=\|u\|_2$,
\begin{equation} \label{eq:2.7}
\|\phi_{\lambda_u}\|_2
\le\|u\|_2+|q(u)|\|\cg_{\lambda_u}\|_2
=2\|u\|_2,
\end{equation}
and 
\begin{equation} \label{eq:2.8}
\|\cg_{\lambda_u}\|_p^p = 
\frac{ \| \cg_1 \|_p^p}{(8 \pi)^{p-3}} |q(u)|^{2(p-3)}\|u\|_2^{2(3-p)}.
\end{equation}
The standard Gagliardo--Nirenberg inequality, 
\eqref{eq:A-positive} and \ef{eq:2.7} yield that
\begin{align*}
\|\phi_{\lambda_u}\|_p^p
\le C_{GN}
\|\nabla\phi_{\lambda_u}\|_2^{\frac{3(p-2)}{2}}
\|\phi_{\lambda_u}\|_2^{\frac{6-p}{2}}
\le 2^{\frac{6-p}{2}} C_{GN} \A(u)^{\frac{3(p-2)}4} \|u\|_2^{\frac{6-p}2}.
\end{align*}
For the singular part, 
\ef{eq:A-positive} and \ef{eq:2.8} give
\begin{align*}
|q(u)|^p\|\cg_{\lambda_u}\|_p^p
&= \frac{ \| \cg_1 \|_p^p}{(8 \pi)^{p-3}} |q(u)|^{3(p-2)}\|u\|_2^{2(3-p)}
= \frac{ \| \cg_1 \|_p^p}{(8 \pi)^{p-3}} 
\left(\frac{|q(u)|^4}{\|u\|_2^{2}}\right)^{\frac{3(p-2)}4} \|u\|_2^{\frac{6-p}2} \\
&\le (8 \pi)^{\frac{p}{2}} \| \cg_1 \|_p^p \A(u)^{\frac{3(p-2)}4} \|u\|_2^{\frac{6-p}2}.
\end{align*}
Finally, since
\[
\|u\|_p^p\le2^{p}
\bigl(\|\phi_{\lambda_u}\|_p^p
+|q(u)|^p\|\cg_{\lambda_u}\|_p^p\bigr),
\]
we obtain \eqref{eq:GN}. 
Especially, the constant $C_p$ is independent of the choice of $\l$.
\end{proof}

\subsection{Variational setting} \ 

In this section, we perform a variational setting of \ef{eq}.
First as in \cite{AP, BL, PW1, PW2}, 
we decompose the nonlinear term $g$ as follows.
We put
\begin{equation}\label{g1def}
g_1(s):=
\begin{cases}
\left(g(s)+\omega s \right)^+ & \hbox{for }s\ge 0,
\\
0 & \hbox{for }s< 0,
\end{cases}
\end{equation}
$g_2(s):=g_1(s)-g(s)$ for $s\ge 0$ and 
extend $g_2(s)$ as an odd function for $s<0$.
Then from \ef{g2} and \ef{g3}, one has
\begin{align}
\lim_{s\to 0} \frac{g_1(s)}{s} &= 0, \label{g1zero} \\
\lim_{s\to\pm\infty} \frac{g_1(s)}{|s|^{p-1}}&=0, 
\label{g1inf}
\end{align}
where $2<p<3$ is given by \eqref{g3}, and
\begin{equation} \label{g2>}
g_2(s) \ge \omega s, \quad \hbox{for} \ s \ge 0.
\end{equation}
Next we set $G_i(s):=\int_0^s g_i(\tau) \,d\tau$, for $i=1,2$.
Observing that $G_1(s)=0$ for $s<0$, 
we also deduce that, for any $\eps>0$, there exists $C_{\eps}>0$ such that
\begin{equation} \label{g1<}
0 \le g_1(s) \le \eps |s| + C_\eps |s|^{p-1}, \quad \hbox{for} \ s\in \R,
\end{equation}
\begin{equation} \label{G1<}
0 \le G_1(s) \le \frac \eps 2|s|^2 + \frac {C_\eps} {p} |s|^{p}, 
\quad \hbox{for} \ s\in \R.
\end{equation}
Moreover from \ef{g2}, \ef{g3} and \ef{G1<}, 
for suitable $c_1$, $c_2>0$, it holds that
\begin{align} \label{g2<}
\omega |s| &\le |g_2(s)| 
\le g_1(s)+|g(s)|
\le c_1|s|+c_2|s|^{p-1},
 \quad \hbox{for} \ s\in \R, \\
\label{G2<}
\frac{\omega }{2} |s|^2 &\le G_2(s)=G_2(|s|)
\le G_1(|s|)+|G(|s|)|
\le c_1|s|^2+c_2|s|^{p}, \quad \hbox{for} \ s\in \R,
\end{align}
where $p$ is given in \ef{g1inf}.
Similar to $g$, we also extend $g_i$ and $G_i$ to the complex plane by setting
\[
g_i(u)= g_i(|u|) \frac{u}{|u|} \quad \text{and} \quad G_i(u)=G_i(|u|),
\quad \text{for} \ u \in \C, u \ne 0.
\]

Under these preparations, the functional $I$ can be written as
\begin{equation*}
I(u)= \frac 12\|\n \phi_\l\|_2^2+\frac \l 2\|\phi_\l \|_2^2-\frac \l 2\|u\|_2^2
+\frac 12(\a +\xi_\l)|q(u)|^2
+ \int_{\R^3} G_2(u) \,dx - \int_{\R^3} G_1(u) \,dx,
\end{equation*}
for $\lambda >0$ and 
$u=\phi_\l+q(u)\cg_\l\in \Hat$.
Clearly, if $u\in H^1(\R^3)$, then 
\begin{equation*}
I(u)= \frac 12\|\n u\|_2^2
+ \int_{\R^3} G_2(u) \,dx - \int_{\R^3} G_1(u) \,dx.
\end{equation*}
By Proposition \ref{prop:2.1}-\eqref{2.1-2}, \ef{G1<} and \ef{G2<},
one can see that $I$ is well defined on $\Hat$.
Moreover, we have the followings.

\begin{proposition}[\cite{PW3}] \label{prop:2.8}
If $u \in \Hat$ is a critical point of $I$, 
then $u$ is a weak solution of \ef{eq}. 
\end{proposition}

\subsection{Further properties of nontrivial solutions} \

In this subsection, we establish several properties of 
any nontrivial solutions of \ef{eq}. 
First we begin with the following regularity result.

\begin{lemma}[\cite{PW3}] \label{lem:reg}

Let $u \in \Hat$ be a nontrivial weak solution of \ef{eq}
and decompose $u= \phi_\l +q(u) \gl$,  for $\l >0$. Then the following properties hold:

\begin{enumerate} [label=(\roman{*}),ref=\roman{*}]
\item\label{reg-1} $\phi_\l \in C^{1, \kappa}_ {\rm loc}(\Omega)$ 
for some $\kappa \in (0,1)$
and for any $\Omega \subset \mathbb{R}^3 \setminus \{ 0\}$;

\item \label{reg-2}
$\phi_\l \in C(\RT) \cap  L^{\infty}(\RT)$;

\item
$\phi_\l \in H^2(\R^3)$
if $2< p< \frac{5}{2}$.
\end{enumerate}

Especially, any nontrivial weak solution of \ef{eq} satisfies the boundary condition:
\begin{equation} \label{bdry}
\phi_\l(0)= (\alpha + \xi_\l) q(u).
\end{equation}
\end{lemma}

\begin{lemma}[\cite{PW3}] \label{lem:sing}
Let $u \in \Hat$ be a nontrivial weak solution of \ef{eq}, fix $\l>0$
and decompose $u= \phi_\l +q(u) \gl$.
Then $\phi_\l \not\equiv 0$ and 
$q(u)$ can be assumed to be a nonnegative real number, up to phase shift.
\end{lemma}

Now we state the Pohozaev identity for \ef{eq}.

\begin{lemma}[\cite{PW3}] \label{Pohozaev}
Let $u \in \Hat$ be a nontrivial weak solution of \ef{eq}
and decompose $u= \phi_\l + q(u) \gl$ for $\l >0$.
Then $u$ satisfies the following identity:
\begin{equation} \label{eq:4.6}
\begin{aligned}
0 &= \frac{1}{2}\left\|\nabla \phi_\lambda\right\|_2^2
+\frac{\lambda}{2} \left(\left\|\phi_\l\right\|_2^2-\| u\|_2^2\right)
- \l |q(u)|^2 \| \gl \|_2^2 \\
&\qquad +(\alpha + \xi_\l) |q(u)|^2 
- 3 \int_{\R^3} G(u) \,dx.
\end{aligned} 
\end{equation}

\end{lemma}

\begin{remark}
We observe that by Proposition \ref{prop:2.1}-\eqref{2.1-5}, 
the Pohozaev identity \eqref{eq:4.6} can be written also in the following way:
\begin{equation} \label{eq:2.17}
\frac{1}{2}\A(u)+ \alpha |q(u)|^2  -3 \int_{\R^3} G(u) \,dx =0.
\end{equation}
Moreover one finds that 
\begin{equation} \label{eq:2.18}
I(u) = \frac{1}{2} \A(u) + \frac{\alpha}{2} |q(u)|^2 - \irt G(u) \,dx \\
= \frac{1}{3} \A(u) + \frac{\alpha}{6} |q(u)|^2
\end{equation}
for any nontrivial weak solution $u \in \Hat$ of \ef{eq}.

We also note that from \ef{eq:2.3}, the Pohozaev identity can be obtained formally 
as $\frac{d}{dt} I \big( u ( \cdot/t ) \big) \big|_{t=1} =0$.
\end{remark}

Arguing as in \cite{PW3} the following generalization holds.
\begin{lemma}\label{le:Poho-gen}
If $u\in \Hat$ is a critical point of the functional:
\begin{equation*}
J(u)=\frac a 2 \A(u)+\frac{b\a}2|q(u)|^2 -c\irt G(u)dx,
\end{equation*}
with $a,b,c\in \C$ and $a\ne 0$, then it holds that
\begin{equation*}
\frac a 2 \A(u)+b\a|q(u)|^2 -3c\irt G(u)dx=0.
\end{equation*}

\end{lemma}

\section{Existence of a radial ground state solution}

In this section, we establish the existence of a 
radial ground state solution of \ef{eq}.
For this purpose, let us define
by $\CS$ the set of nontrivial radial solutions of \eqref{eq}, namely
\[
\CS:=\{ u\in \Hart \setminus \{0\} \ \mid \ I'(u)=0\}.
\]
By \cite[Theorem 1.3]{PW3}, we know that $\CS\ne \emptyset$. 
We also denote by $m_{\rm rad}$ the ground state energy level among radial solutions,
that is,
\[
m_{\rm rad} := \inf_{u \in \CS} I(u).
\]
Our first goal of this section is the following result.

\begin{proposition} \label{prop:4.7}
Assume \ef{g1}-\ef{g4} and suppose that $\alpha >0$.
Then there exists a radial ground state solution $u_0 \in \Hart$ of \ef{eq},
namely $u_0$ satisfies
\[
I(u_0) = m_{\rm rad} = \min_{u \in \CS} I(u).
\]
\end{proposition}

\begin{proof}
The proof consists of three steps.

\textbf{Step 1}: We first claim that there exists $\delta>0$ such that 
\[
\| u \|_{\Hal} \ge \delta \quad \text{for any} \ u \in \CS.
\]
In fact, from \ef{g2>} and \ef{g1<}, we find that
\[
\begin{aligned}
0& =I^{\prime}(u)[u] \\
&=\|\nabla \phi_\l \|_2^2 +\lambda \|\phi_\l \|_2^2 -\lambda\|u\|_2^2
+(\alpha+\xi_\lambda ) |q(u)|^2 
+ \int_{\R^3} g_2(u) \bar{u} \,dx - \int_{\R^3} g_1(u) \bar{u} \,dx \\
&\ge \|\nabla \phi_\l \|_2^2+\lambda\|\phi_\l \|_2^2
+(\omega-\lambda -\varepsilon )\| u\|_2^2
+(\alpha+\xi_\lambda ) |q(u)|^2 -C_{\varepsilon} \| u\|_p^p.
\end{aligned}
\]
Taking $\l \in (\omega_{\alpha}, \omega)$ and 
$\eps = \frac{\omega - \l}{2}$, we obtain
\[
0 \ge \| u\|_{\Hal}^2-C\| u \|_{\Hal}^p,
\]
from which we conclude.

\textbf{Step 2}: We show that
\[
m_{\rm rad} = \inf_{u \in \CS} I(u) \ge 0.
\]
Now if $u \in \CS$, we can apply Proposition \ref{prop:2.8},
Lemma \ref{lem:reg}, and Lemma \ref{Pohozaev}
to show that \ef{eq:4.6} holds for $u$.
Then 
from \ef{eq:2.18} and Lemma \ref{lem:2.4}, 
one finds that
\begin{equation*} \label{eq:4.16}
I(u)= \frac{1}{3} \A(u) + \frac{\alpha}{6} |q(u)|^2
> 0.
\end{equation*}
By the arbitrariness of $u\in \CS$, we deduce that $m_{\rm rad} \ge0$.

\textbf{Step 3}: We prove that $m_{\rm rad}$ is attained and positive.

\noindent
By Step 2, there exists a minimizing sequence $\{ u_n \} \subset \CS$ 
such that $I(u_n)\to m_{\rm rad}$. 
Arguing as in \cite[Lemma 5.5]{PW3}, we deduce that $\{u_n\}$ is bounded in $\Hat$. 
Fix $\l>0$ and let us write $u_n=\phi_n+q_n \cg_\l$. 
Then there exist $\phi_0\in \HT$ and $q_0\in \C$ such that, up to subsequence, 
$\phi_n \weakto \phi_0$ weakly in $\HT$ and $q_n \to q_0$, as $n \to +\infty$. 
We set $u_0=\phi_0+q_0\cg_\l$. 
Arguing as in the proof of \cite[Proposition 5.8]{PW3}, 
we deduce that $u_n \to u_0$ strongly in $\Hat$ 
and $u_0\in \Hart$ is a critical point to $I$. 
There are two possibilities: either $m_{\rm rad} =0$ or $m_{\rm rad} >0$. 
The former case is not possible by Step 1 because, otherwise, $\|u_n\|_{\Hal}\to 0$.
Therefore we get $I(u_0)=m_{\rm rad}>0$, 
and hence $u_0\in \CS$ is a radial ground state of \ef{eq}.
\end{proof}

Next we aim to prove that $q(u_0) \ne 0$ 
for any radial ground state solution $u_0 \in \Hart$ of \ef{eq},
which implies that the radial ground state solution obtained 
in Proposition \ref{prop:4.7} is actually singular.
For this purpose, let us recall some facts for the scalar field equation
\begin{equation} \label{eq:4.7}
- \Delta u =g(u) \qquad \text{in} \ \R^3
\end{equation}
in the complex-valued setting. 
To clarify the difference with \ef{eq}, 
let us write the energy functional $I_0$ 
associated with \ef{eq:4.7} as
\[
I_0(u) = \frac{1}{2} \| \nabla u \|_2^2 - \irt G(u) \,dx, 
\qquad \text{for } u \in H^1(\R^3,\C).
\]
We also denote by $m_0$ the ground state energy level for $I_0$, namely,
\[
m_0 := \inf_{u \in \S_0}I_0(u), \quad \S_0 
= \left\{ u \in H^1(\R^3,\C) \setminus \{ 0 \} \ \mid \ I_0'(u)=0 \right\}.
\]
If $m_0$ is achieved by some $u \in H^1(\R^3,\C)$,
$u$ is said to be a \textit{ground state solution} of \ef{eq:4.7}.

Then we have the following.

\begin{lemma}[\cite{PW3}] \label{lem:4.8}
Assume \ef{g1}-\ef{g4}. Then the following hold:

\begin{enumerate} [label=(\roman{*}),ref=\roman{*}]

\item there exists $w \in H^1(\R^3:\C)$ such that 
$I_0(w)=m_0$ and $I'_0(w)=0$;

\item\label{4.8-2} any ground state solution of \ef{eq:4.7} is
real-valued and positive on $\RN$, up to phase shift;

\end{enumerate}

\end{lemma}

Using Lemma \ref{lem:4.8}, we are able to prove the following.

\begin{proposition} \label{prop:4.9}
Let $u_0 \in \Hart$ be any radial ground state solution of \ef{eq}.
Then it holds that $q(u_0) \ne 0$.
\end{proposition}

\begin{proof}
We start proving that 
\begin{equation}\label{mm}
m_{\rm rad} \le m_0.
\end{equation}
Let us denote the mountain pass level associated to $I$, namely
\begin{equation*}% \label{MP}
\sigma:=\inf_{\g \in \G }\max_{t\in[0,1]}
I(\g(t)),
\end{equation*}
where
\begin{equation*}
\Gamma := \left\{ \g \in C\big([0,1],\Har\big) \ : \ \g(0)=0,
I(\g(1))< 0\right\}.
\end{equation*}
By \cite{PW3} we know that there exists $v\in \Hart$ such that $I(v)=\sigma$ and $I'(v)=0$. 
Therefore $v\in \CS$ and so $m_{\rm rad} \le \sigma$. 
On the other hand, as observed in the proof of \cite[Proposition 5.8]{PW3}, we have that $\sigma\le m_0$, deducing \eqref{mm}.

Moreover if $q(u_0)=0$, we have $u_0= \phi_\l \in H^1(\R^N,\C) \setminus \{0 \}$, 
yielding that
\[
I(u_0) = I_0(\phi_\l) \quad \text{and} \quad
I'(u_0)|_{H^1(\RN)} = I_0'(\phi_\l).
\]
This implies that 
\[
m_{\rm rad} = I(u_0) = I_0(\phi_\l) \ge m_0,
\]
and hence 
\[
I_0(\phi_\l) = m_0 \quad \text{and} \quad I_0'(\phi_\l) =0,
\]
namely, $\phi_\l$ is a ground state solution of \ef{eq:4.7}.
Then by Lemma \ref{lem:4.8}-\eqref{4.8-2}, 
it holds that $\phi_\l$ is real-valued and positive on $\RN$, up to phase shift.

On the other hand, since $u_0$ is a weak solution of \ef{eq},
we can see by Lemma \ref{lem:reg} that 
$u_0$ satisfies the boundary condition \ef{bdry}.
But if $q(u_0)=0$, \ef{bdry} shows that $\phi_\l(0)=0$,
contradicting to the positivity of $\phi_\l$.
Thus we conclude that $q(u_0) \ne 0$, as claimed.
\end{proof}

Now Theorem \ref{thm:1.2} follows by Propositions \ref{prop:4.7} and \ref{prop:4.9}.

\section{Existence of a ground state solution}

In this section, we establish the existence of a ground state solution of \ef{eq}
when $\alpha>0$.
We recall that the ground state energy level $m$ is defined by
\[
m := \inf_{u \in \S} I(u), \quad
\S := \{ u \in \Hat \setminus \{ 0\} \mid I'(u)=0 \}.
\]
At this stage, we don't require that $\S \ne \emptyset$ a priori.
We also set
\[
\begin{aligned}
\P &:= \{ u \in H^1_\a(\RT) \setminus \{ 0\} \mid P(u)=0 \}, \\
P(u) &:= \frac{1}{2}\| \nabla \phi_\l \|_2^2
+\frac{ \lambda}{2} \big( \|\phi_\l \|_2^2 -\| u \|_2^2 \big)
+ \frac{1}{2} \xi_\l |q(u)|^2 + \alpha |q(u)|^2  
-3 \irt G(u) \,d x.
\end{aligned}
\]
If $I'(u)=0$, then by Proposition \ref{prop:2.8}, Lemma \ref{lem:reg}, 
and Lemma \ref{Pohozaev}, it follows that $P(u)=0$.
To prove the attainability of $m$, we first 
establish the uniqueness of a maximum point of the fibering map 
$I \big( u(\cdot/t) \big)$, which particularly implies that $\P \ne \emptyset$
without relying on Theorem \ref{main}.

\begin{lemma} \label{lem:5.3}
Assume \ef{g1}-\ef{g4} and suppose $\alpha >0$.
For any $u \in H^1_{\alpha}(\R^3) \setminus \{ 0 \}$,  
there exists a unique $t_0>0$ such that $u ( \cdot/t_0 ) \in \P$ 
if and only if $u$ satisfies
\begin{equation}\label{G>0}
\int_{\R^3} G(u) \,dx>0.
\end{equation}
If further $P(u) \le 0$, then \eqref{G>0} holds and $0<t_0 \le 1$.
\end{lemma}

\begin{proof}
We fix $u\in \Hat\setminus\{0\}$.
Using \ef{2.2}, we define a $C^1$-function $f(t)$ defined on $(0,\infty)$  by
\[
f(t)= I(u(\cdot/t))
=\frac{t}{2} \A(u)  
+\frac{\alpha t^2 }{2}  |q(u)|^2
-t^3 \int_{\mathbb{R}^3} G(u) \,dx.
\]
Suppose that there exists $t_0>0$ such that $f'(t_0)=0$.
Then considering $0=t_0 f'(t_0)$ and using \ef{eq:2.17},
we deduce that $P \big( u (\cdot/t_0 ) \big) =0$. 
Conversely if $f'(t) \ne 0$ for all $t>0$, 
there is no $t_0>0$ such that $u (\cdot/t_0 ) \in \P$.
If $q(u)=0$, it is standard to show that such $t_0$ uniquely exists
if and only if \ef{G>0} holds.
Thus we deal with the case $q(u)\neq 0$.

Taking $\l _u= \frac{|q(u)|^4}{64 \pi^2 \| u \|_2^4}$
as in Lemma \ref{lem:2.4}, we get
\[\begin{aligned}
f(t)&=\frac{t}{2}\left( \|\nabla \phi_{\l_u} \|_2^2
+\frac{|q(u)|^4\|\phi_{\l_u} \|_2^2}{64\pi^2\|u\|_2^4 }
+\frac{|q(u)|^4}{64\pi^2\|u\|_2^2 }\right)
+\frac{\alpha t^2 }{2} |q(u)|^2
-t^3 \int_{\mathbb{R}^3} G(u) \,dx \\
&=At+Bt^2-Ct^3,
\end{aligned}\]
where
\[
A:= \|\nabla \phi_{\l_u} \|_2^2
+\frac{|q(u)|^4\|\phi_{\l_u} \|_2^2}{64\pi^2\|u\|_2^4 }
+\frac{|q(u)|^4}{64\pi^2\|u\|_2^2 }, \quad
B:=\frac{\alpha }{2} |q(u)|^2,\quad
C:= \int_{\mathbb{R}^3} G(u) \,dx.
\]
Under the assumption \ef{G>0}, it follows that $A,B,C>0$. 
Therefore $f(t) >0$ for sufficiently small $t>0$
and $f(t) \to - \infty$ as $t \to \infty$. 
Moreover, there exists a unique $t_0>0$ such that $f'(t_0)=0$,
which can be written as 
\[
t_0=\frac{B+\sqrt{B^2+3AC}}{3C}.
\]
If $\irt G(u) \,dx \le 0$, one has $C \le 0$ and hence
there is no $t_0>0$ such that $f'(t_0)=0$.

\smallskip
Next suppose that $P(u) \le 0$.
By Lemma \ref{lem:2.4}, we deduce that \eqref{G>0} holds 
and so $u (\cdot/t_0 ) \in \P$ for a unique $t_0>0$. 
Moreover since $f'(1)=P(u)\le 0$, we conclude that $0<t_0\le 1$.
\end{proof}

Similarly to \cite[Proposition 4.1]{PW3},
one can show that $P$ is of the class $C^1$.
Next we establish the following lemma.

\begin{lemma} \label{lem:5.1}
Assume \ef{g1}-\ef{g4} and suppose $\alpha >0$.
Then the set $\P$ is a codimension one manifold,
bounded away from zero.
Moreover $\P$ is a natural constraint for the functional $I$.
\end{lemma}

\begin{proof}
We argue as in \cite{PoSe, PW2, Sha} and divide the proof into four steps.

\textbf{Step 1}: \ $\P$ is bounded away from zero. \\
Recalling \ef{eq:2.17}, each $u\in \Hat$ with $P(u) \le 0$ satisfies
\begin{equation*}
\frac 12 \A(u)+\a |q(u)|^2 \le 3\irt G(u) \,dx.
\end{equation*}
Therefore, combining \eqref{eq:GN}, \eqref{G1<} and \eqref{G2<}, we obtain
\begin{equation}
\frac12\A(u)+\alpha|q(u)|^2+\frac{3\omega}{4}\|u\|_2^2
\le C \| u\|_p^p 
\le C \A(u)^{\frac{3(p-2)}4} \|u\|_2^{\frac{6-p}2},
\label{eq:key-inequality}
\end{equation}
for any $u \in \Hat$ with $P(u) \le 0$.
We note that all constants in \ef{eq:key-inequality} are independent of $\l$.
Young's inequality
gives a constant $C'>0$ independent of $\l$ such that
\[
C \A(u)^{\frac{3(p-2)}4} \|u\|_2^{\frac{6-p}2}
\le\frac{3\omega}{8}\|u\|_2^2+C'\A(u)^3.
\]
Using this estimate in \eqref{eq:key-inequality}, we get
\[
\frac12\A(u)\le\frac12\A(u)+\alpha|q(u)|^2+\frac{3\omega}{8}\|u\|_2^2
\le C'\A(u)^3,
\]
and thus
\begin{equation}\label{A>C}
\A(u) \ge \frac{1}{\sqrt{2C'}}>0 
\quad \text{for all} \ u \in \Hat \ \text{with} \ P(u) \le 0.
\end{equation}
Especially, we have 
\begin{equation*}
\|u\|_{\Hal}^2 =\A(u)+\l \|u\|_2^2+\a |q(u)|^2\ge C>0
\end{equation*}
for any $u \in \P$ and some $C>0$ independent of $\l$.

\textbf{Step 2}: \ If $P'(u)=0$, then $u$ satisfies the identity $Q(u)=0$, where
\[
Q(u) := \frac{1}{2} \A(u) +2\alpha |q(u)|^2 - 9 \int_{\R^3} G(u) \,dx.
\]
This is a direct consequence of Lemma \ref{le:Poho-gen}.

\textbf{Step 3}: \ $\P$ is a codimension one manifold. \\
Suppose by contradiction that there exists $u \in \P$ such that $P'(u)=0$.
Then by Step 2 and from $0= P(u)-\frac{1}{3}Q(u)$, we obtain
$0= \frac{1}{3} ( \A(u) + \alpha |q(u)|^2)$.
Being $\a>0$, this contradicts \ef{A>C} and Lemma \ref{lem:2.4}.
Hence $P'(u) \ne 0$ for any $u \in \P$.

\textbf{Step 4}: \ $\P$ is a natural constraint for $I$. \\
Let $u \in \P$ be a critical point of $I|_\P$.
By Step 3, we are able to apply the method of Lagrange multiplier
to obtain the existence of $\mu \in \R$ such that 
\[
I'(u)= \mu P'(u).
\]
So $u$ is a critical point of 
\begin{equation}\label{eq:F}
F_\mu(u):=I(u)-\mu P(u)
=\frac{1-\mu}{2}\mathcal A(u)
+\frac{\alpha(1-2\mu)}2|q(u)|^2-(1-3\mu)\irt G(u)dx.
\end{equation}
For $\mu\ne1$, by Lemma \ref{le:Poho-gen}, we deduce that $u$ satisfies
\begin{equation}
P(u)-\mu Q(u)=0.
\label{eq:F-pohozaev}
\end{equation}
Then by Step 2, it follows that
\[
P(u)=\mu Q(u) =3 \mu P(u) -\mu ( \A(u) + \alpha |q(u)|^2 ).
\]
Since $P(u)=0$ and $u \in H^1_\alpha(\R^3) \setminus \{0 \}$, 
we deduce that $\mu =0$, as desired.

There is a separate elementary argument for the degenerate case $\mu=1$.
In that case,
\[
F_1(u)=-\frac\alpha2|q(u)|^2+2\irt G(u)dx.
\]
Testing $F_1'(u)=0$ with regular compactly supported variations gives
$g(u)=0$ almost everywhere. Changing variations then gives $q(u)=0$.
Thus it follows that $u\in H^1(\RT)$. 
By \eqref{g2}, there is a $\delta>0$ such that
$g(s)<0$ for $0<s<\delta$.
Hence $|u|$ takes values only in
$\{0\}\cup[\delta,\infty)$ almost everywhere. 
The Lipschitz truncation:
\[
w(x)=\min\left\{\frac{2|u(x)|}{\delta},1\right\}
\]
belongs to $H^1(\R^3)$ and has zero gradient almost everywhere.
Hence $w \equiv 0$, and therefore $u \equiv 0$, 
which is a contradiction to $u \in \Hat \setminus \{0 \}$.
\end{proof}

Recalling the definitions in \eqref{def:m} and \eqref{def:b}, we have the following.

\begin{lemma} \label{lem:5.2}
Assume \ef{g1}-\ef{g4} and suppose $\alpha >0$.
Then we have $0< b \le m$.
Moreover if $b$ is attained,
then it holds that $b=m>0$.
\end{lemma}

\begin{proof}
First we observe that for $\l >0$ and $u= \phi_\l +q(u) \gl \in \P$, it holds that
\begin{align} \label{eq:5.3}
I(u) 
=\frac{1}{3}\A(u) +\frac{1}{6} \alpha |q(u)|^2. 
\end{align}
So we deduce that $b>0$ by \eqref{A>C}.

If $I'(u)=0$, then Lemma \ref{Pohozaev} implies that $u \in \P$
and hence $b \le m$.
On the other hand when there exists $u_0 \in \P$ such that $b=I(u_0)$,
then by Lemma \ref{lem:5.1}, we have $I'(u_0)=0$.
This implies that $\S \ne \emptyset$ 
and hence $m \le I(u_0)=b$. 
This completes the proof.
\end{proof}

The next lemma is a key ingredient of our result,
which enables us to prove the boundedness of 
minimizing sequences for $b$.

\begin{lemma}\label{le:bounded}
Assume \ef{g1}-\ef{g4} and suppose $\alpha >0$.
Let $\lambda>0$ be arbitrarily given. 
There exists $C>0$ independent of $\l$ such that
\begin{equation}
\|u\|_{\Hal}^2
\le6I(u)+C \l I(u)^3
\quad \text{for any} \ u\in\mathcal P.
\label{eq:norm-bound}
\end{equation}
Consequently, every sequence $\{u_n\} \subset \mathcal P$, with $\{I(u_n)\}$ bounded,
 
is bounded in $\Hat$. 
In particular, every minimizing sequence for $b$ is bounded.
\end{lemma}

\begin{proof}
By \eqref{eq:key-inequality}, we have
\[
\frac{3\omega}{4}\|u\|_2^2\le  C \A(u)^{\frac{3(p-2)}4} \|u\|_2^{\frac{6-p}2}
\quad \text{for} \ u \in \P.
\]
The Young inequality and \ef{eq:5.3} yield that for $u \in \P$,
\begin{equation}
\|u\|_2^2\le C \A(u)^3\le C I(u)^3.
\label{eq:mass-bound}
\end{equation}
In addition, \eqref{eq:5.3} also implies that 
\[
\A(u)+\alpha|q(u)|^2
\le2\A(u)+\alpha|q(u)|^2=6I(u).
\]
This last inequality and \eqref{eq:mass-bound} prove
\eqref{eq:norm-bound}, 
because $\| u \|_{\Hal}^2 = \A(u) + \l \| u \|_2^2 + \alpha |q(u)|^2$.

Now the latter part of the statement follows readily by \eqref{eq:norm-bound}.
\end{proof}

\begin{proposition} \label{prop:5.4}
Assume \eqref{g1}-\eqref{g5} and suppose $\alpha>0$.
Then there exists a ground state solution $u_0 \in H^1_{\alpha}(\R^3)$ of \ef{eq},
namely $u_0$ satisfies
\[
I(u_0) = m
 = \min_{u \in \S} I(u).
\] 
\end{proposition}

\begin{proof}
We argue as in \cite{AW, PW2}.
Let $\{ u_n \} \subset \P$ be a minimizing sequence for $b$,
which is well-defined from $b>0$.
Let us take $\l=3\omega$
and decompose $u_n= \phi_n + q(u_n) \cg_{3\omega}$.
Up to phase shift, we may also assume that $q(u_n) \ge 0$.
Putting $\tilde{u}_n= | \phi_n | + q(u_n) \cg_{3\omega}$ so that $q(\tilde{u}_n)=q(u_n)$,
we have the pointwise inequality:
\begin{equation} \label{eq:5.5}
| \nabla | \phi_n| | \le | \nabla \phi_n|
\quad \text{and} \quad 
|u_n| \le |\tilde{u}_n| \quad \text{a.e. in} \ \R^3. 
\end{equation}

For $n \in \N$, let $\phi_n^*$ be the Schwarz symmetrization of $|\phi_n|$
and define $u_n^*= \phi_n^* + q(u_n) \cg_{3\omega}$ so that $q(u_n^*)=q(u_n)$.
Note that $u_n^*$ is radially symmetric because so is $\cg_{3\omega}$.
Observe, moreover, that as in \cite[Proposition 2.4]{ABCT2} we get
\begin{equation}\label{33}
\|u_n\|_2^2\le \|u_n^*\|_2^2.
\end{equation}
We mention that \eqref{g5} implies that, for all $s\ge 0$, 
$g_1(s)= g(s)+ \omega s$ and $g_2(s)=\omega s$
by \ef{g1def} and $G_1(s)$ is convex on $\R$.
Moreover, $G_1(s)$ is even and non-decreasing on $[0,\infty)$.
Then we are able to apply the rearrangement inequality due to
\cite[Theorem 2.2]{AL} to obtain
\begin{equation} \label{eq:5.6}
\irt G_1(u_n) \,dx \le 
\int_{\mathbb{R}^3} G_1(\tilde{u}_n) \,d x 
\le \int_{\mathbb{R}^3} G_1(u_n^*) \,d x.
\end{equation}
Thus from \ef{eq:5.5}, \ef{eq:5.6} and 
the Polya-Szeg\"o inequality (see \cite{ABCT2}), we get
\[
\begin{aligned}
0 &= P(u_n) \\
&= \frac{1}{2} \| \nabla \phi_n \|_2^2
+\frac{3 \omega}{2} (\| \phi_n \|_2^2- \| u_n \|_2^2)
+\frac{1}{2} \xi_{3\omega} |q(u_n)|^2 
+\alpha |q(u_n)|^2 
- 3\int_{\mathbb{R}^3} G(u_n) \,d x \\
&= \frac{1}{2} \|\nabla \phi_n \|_2^2
+\frac{3\omega}{2} \| \phi_n \|_2^2
+\frac{1}{2} \xi_{3\omega} |q(u_n)|^2
+ \alpha | q(u_n)|^2 -3 \int_{\R^3} G_1(u_n) \,d x \\
&\ge \frac{1}{2} \| \nabla |\phi_n| \|_2^2
+\frac{3 \omega}{2} \| |\phi_n |\|_2^2
+\frac{1}{2} \xi_{3\omega} | q(\tilde{u}_n)|^2 
+ \alpha |q(\tilde{u}_n)|^2 -3 \int_{\R^3} G_1(\tilde{u}_n) \,d x \\
&\ge \frac{1}{2} \| \nabla |\phi_n|^* \|_2^2
+\frac{3 \omega}{2} \| |\phi_n|^* \|_2^2
+\frac{1}{2} \xi_{3\omega} | q(u_n^*)|^2
+ \alpha |q(u_n^*)|^2 -3 \int_{\R^3} G_1(u_n^*) \,d x \\
&= \frac{1}{2} \| \nabla |\phi_n|^* \|_2^2
+\frac{3 \omega}{2} (\| |\phi_n|^* \|_2^2- \| u_n^* \|_2^2)
+\frac{1}{2} \xi_{3\omega} |q(u_n^*)|^2 
+ \alpha |q(u_n^*)|^2 
- 3\int_{\mathbb{R}^3} G(u_n^*) \,d x \\
&= P(u_n^*).
\end{aligned}
\]
Then by Lemma \ref{lem:5.3}, 
there exists a unique $t_n \in (0,1]$ such that 
$v_n := u_n^* ( \cdot/t_n ) \in \P$.
We write 
\[
v_n(x)= \phi_n^*\left( t_n^{-1}x \right) 
+q(u_n^*) \cg_{3\omega} \left( t_n^{-1}x \right)
= \psi_n(x) + q(v_n)  \cg_{3\omega/t^2} (x).
\]
Applying the Polya-Szeg\"o inequality again, using \eqref{33} and
recalling that $q(u_n^*)= t_n^{-1} q(v_n)$ by \eqref{2.4-2}, 
we obtain
\begin{align*}
b+o(1) = I(u_n)&=\frac{1}{3}\A(u_n)
+\frac{1}{6} \alpha |q(u_n)|^2
\\
&\ge \frac{1}{3}\A(u_n^*)
+\frac{1}{6} \alpha |q(u_n^*)|^2
\\
&\ge\frac{t_n}{3}\A(u_n^*)
+\frac{t_n^2}{6} \alpha |q(u_n^*)|^2
\\
&=\frac{1}{3}\A(v_n)
+\frac{1}{6} \alpha |q(v_n)|^2
=I(v_n)\ge b
\end{align*}
yielding that $\{ v_n \} \subset \P$ is also a minimizing sequence for $b$.
Then using Lemma \ref{le:bounded}, 
$\{ v_n\} \subset \Hart$ satisfies
\begin{equation} \label{eq:4.12}
\| v_n \|_{H_{\alpha, 3 \omega}^1}^2 
\le 6b + C \omega b^3 + o(1).
\end{equation}
At this stage, we have chosen $\l = 3 \omega$.
However since the value of $I$ is independent of $\l$,
$\{ v_n \} \subset \Hart$ is a minimizing sequence for $b$
regardless of the choice of $\l$.
Moreover by \ef{equiv} and \ef{eq:4.12}, it follows that 
$\| v_n \|_{H_{\alpha, \l}^1}$ is bounded for any $\l>0$.

Now we fix $\lambda>0$ and write
\[
v_n=\phi_n+q_n\gl.
\]
By the boundedness of $\{ v_n\} $ in $\Hat$, up to a subsequence, it follows that
\[
\phi_n\rightharpoonup\phi\quad\text{in }H^1_{\rm rad}(\RT)
\qquad \text{and} \qquad q_n\to q.
\]
We put $u_0 := \phi_\l+q \gl$.
Then by the uniqueness of charge, it holds that $q_n= q(v_n)$ and 
$q=q(u_0)$. 
The compact radial Sobolev embedding and the integrability of $\gl$
give us that
\begin{equation}
v_n\to u_0 \quad\text{strongly in }L^p(\mathbb R^3) \quad \text{for} \ 2<p<3.
\label{eq:radial-convergence}
\end{equation}
Then it is standard to prove that
\begin{equation}
\irt G_1(v_n)dx \to\irt G_1(u_0)dx,
\label{eq:G1-convergence}
\end{equation}
see e.g. \cite{BL}. 

Under \eqref{g5}, it follows that $G_2(s)= \frac{\omega}{2} |s|^2$, and hence
\[
0= P(v_n)=\frac12\mathcal A(v_n)+\alpha|q_n|^2
+\frac{3\omega}{2}\|v_n\|_2^2-3\irt G_1(v_n)dx.
\]
%The positive continuous quadratic form $\mathcal A$ is weakly lower semicontinuous. 

Lemma \ref{inner}, together with weak lower semicontinuity of the mass,
charge convergence, and \eqref{eq:G1-convergence}, give us that $P(u_0)\le0$. 
Then \eqref{A>C} ensures that $u_0 \not\equiv 0$.

By Lemma \ref{lem:5.3}, there is a unique $t_0\in (0,1]$ such that 
$(u_0)_{t_0}=u_0(\cdot/t_0)\in\mathcal P$.
Then by Lemma \ref{inner} and \ef{2.4-2}, one has
\begin{equation}
\begin{aligned}
b\le I \big( (u_0)_{t_0} \big) 
&=\frac{1}{3}\A\big( (u_0)_{t_0} \big) +\frac{1}{6} \alpha |q\big( (u_0)_{t_0} \big)|^2
\\
&=\frac{t_0}{3}\A(u_0) +\frac{t_0^2}{6} \alpha |q(u_0)|^2
\\
&\le\frac{1}{3}\A(u_0) +\frac{1}{6} \alpha |q(u_0)|^2 
\\
&\le\liminf_{n\to\infty}\left(\frac{1}{3}\A(v_n)
+\frac{1}{6} \alpha |q(v_n)|^2 \right)
=\liminf_{n\to\infty}I(v_n)=b.
\label{eq:limit-chain}
\end{aligned}
\end{equation}
Since $\mathcal A(u_0)>0$ by \ef{A>C}, we deduce that $t_0=1$.
Consequently one finds that $u_0 \in\mathcal P$ and $I(u_0)=b$.
Moreover since $q_n\to q$, this also yields that
$\mathcal A(v_n)\to\mathcal A(u_0)$.
The identities $P(v_n)=P(u_0)=0$ and \eqref{eq:G1-convergence} now give
$\|v_n\|_2^2\to\| u_0\|_2^2$. Therefore it holds that
\[
\|v_n\|_{\Hal}^2
=\mathcal A(v_n)+\alpha|q_n|^2+\lambda\|v_n\|_2^2
\to
\| u_0 \|_{\Hal}^2,
\]
which implies that
$v_n\to u_0$ strongly in $\Hat$. 
Then by Lemma \ref{lem:5.2}, we have $I(u_0)=b=m$,
from which we conclude that $u_0$ is a ground state solution of \ef{eq}.
This ends the proof.
\end{proof}

\begin{remark} \label{rem:4.6}
We emphasize that Proposition \ref{prop:5.4} does not rely on 
the existence of a nontrivial solution of \ef{eq} which was obtained in \cite{PW3}.
Particularly, Proposition \ref{prop:5.4} provides an alternative proof 
of the existence of a nontrivial solution of \ef{eq}.

In \cite{PW3}, the proof was based on the mountain pass theorem,
and the most important part was to obtain the boundedness of
Palais-Smale-Pohozaev sequences.
This was carried out by applying twice blow-up type arguments 
\cite[Lemma 5.5]{PW3}. 

On the other hand, our proof is based on the new inequality \ef{eq:norm-bound},
which enables us to prove the boundedness of Palais-Smale-Pohozaev 
sequences without using blow-up type arguments.
\end{remark}

\begin{proposition} \label{prop:5.5}
Assume \eqref{g1}-\eqref{g5} and suppose that $\alpha>0$.
Then any ground state of \ef{eq} is positive and radially symmetric
up to phase shift.
\end{proposition}

\begin{proof}
Let $\lambda=3\omega$ and $u_0= \phi_{3\omega}+q(u_0) \cg_{3\omega} \in H_\alpha^1(\R^3)$ be a 
ground state solution of \ef{eq}.
Arguing as Proposition \ref{prop:4.9}, one finds that $q(u_0) \ne 0$.
Then by Lemma \ref{lem:sing}, up to phase shift, 
we may assume that $q(u_0)>0$.
Letting $\tilde{u}_0 = | \phi_{3\omega}| + q(u_0) \cg_{3\omega}$, 
one has
\begin{equation} \label{eq:5.7}
q(\tilde{u}_0) = q(u_0), 
\quad |u_0| \le | \tilde{u}_0|, \quad \text{and} \quad \big| \nabla | \phi_{3\omega} | \big| \le | \nabla \phi_{3\omega} |.
\end{equation}

Now we claim that
\begin{equation} \label{eq:5.8}
\big| \nabla | \phi_{3\omega} | \big| = | \nabla \phi_{3\omega} |
\quad \text{a.e. in} \ \R^3.
\end{equation}
Indeed suppose by contradiction that 
$\mathcal{L} \left( \{ x \in \R^3 \mid 
\big| \nabla | \phi_{3\omega} | (x) \big| < |\nabla \phi_{3\omega} (x)| \} \right) >0$,
where $\mathcal{L}(A)$ is the Lebesgue measure of the set $A$.
Then it follows from (\ref{g5}) that
\[
\begin{aligned}
0= P(u_0)
&= \frac{1}{2} \|\nabla \phi_{3\omega} \|_2^2
+\frac{3 \omega}{2} \|\phi_{3\omega} \|_2^2
+\frac{1}{2} \xi_{3\omega} |q(u_0)|^2 
+ \alpha |q(u_0)|^2 -3 \int_{\mathbb{R}^3} G_1(u_0) \,d x \\
&> \frac{1}{2} \left\| \nabla | \phi_{3\omega}| \right \|_2^2
+\frac{3\omega}{2} \| |\phi_{3\omega}| \|_2^2
+\frac{1}{2} \xi_{3\omega} |q(\tilde{u}_0)|^2 
+ \alpha |q(\tilde{u}_0)|^2 -3 \int_{\R^3} G_1(\tilde{u}_0) \,dx \\
&=P(\tilde{u}_0),
\end{aligned}
\]
and hence $v_0:= \tilde{u}_0 (\cdot/t_0) \in \P$
for some $t_0 \in (0,1)$, by Lemma \ref{lem:5.3}.
We write 
\[
v_0(x)= \left| \phi_{3\omega} \left( t_0^{-1}x \right) \right|
+q(\tilde{u}_0) \cg_{3\omega} \left( t_0^{-1}x \right)
=\psi_{3\omega}(x) + q(v_0) \cg_{3\omega/t_0^2} (x).
\]
Then one finds from \ef{eq:5.7} and $q(\tilde{u}_0)=t_0^{-1} q(v_0)$ that
\begin{align*}
m= I(u_0)&=\frac{1}{3}\A(u_0)
+\frac{1}{6} \alpha |q(u_0)|^2
\\
&> \frac{1}{3}\A(\tilde{u}_0)
+\frac{1}{6} \alpha |q(\tilde{u}_0)|^2
\\
&> \frac{t_0}{3}\A(\tilde{u}_0)
+\frac{t_0^2}{6} \alpha |q(\tilde{u}_0)|^2
\\
&=\frac{1}{3}\A(v_0)
+\frac{1}{6} \alpha |q(v_0)|^2
=I(v_0)\ge b =m
\end{align*}
from which we arrive at a contradiction 
and hence \ef{eq:5.8} holds.

As in the proof of Proposition \ref{prop:5.4}, since 
\[
\int_{\R^3} G_1(u_0) \,dx\le \int_{\R^3} G_1(\tilde{u}_0) \,dx,
\] 
we deduce that
\[
0=P(u_0)\ge P(\tilde{u}_0).
\]
Therefore,  there exists $t_0\in (0,1]$ such that  $v_0:= \tilde{u}_0 (\cdot/t_0) \in \P$. 
Repeating the arguments of the proof of Proposition \ref{prop:5.4}, we get
\begin{align*}
m= I(u_0)&=\frac{1}{3}\A(u_0)
+\frac{1}{6} \alpha |q(u_0)|^2
\\
&\ge \frac{1}{3}\A(v_0)
+\frac{1}{6} \alpha |q(u_0)|^2
=I(v_0)\ge b=m.
\end{align*}
Hence, by \eqref{eq:5.7} and \eqref{eq:5.8}, 
\begin{equation*}
0=\A(u_0)-\A(\tilde{u}_0)
=3\omega(\|\tilde{u}_0\|_2^2-\|u_0\|_2^2)
=6\omega q(u_0)\irt \cg_{3\omega}\left(|\phi_{3\omega}|-\re \phi_{3\omega}\right)dx\ge 0
\end{equation*}
and since the integrand of the last integral is non-negative and $\cg_{3\omega}>0$, 
we conclude that  $|\phi_{3\omega}|=\re \phi_{3\omega}$. 
Thus since $\phi_{3\omega} \ge 0$, $q(u_0)>0$ and $\cg_{3\omega}>0$,
it follows that $u_0>0$ on $\R^3$.

Finally we prove that $u_0$ is radially symmetric.
Let us define $u_0^*=\phi_{3\omega}^*+q(u_0)\cg_{3\omega}$.
Since
\begin{equation}\label{pippo}
\|\n \phi_{3\omega}^*\|_2^2\le \|\n \phi_{3\omega}\|_2^2 \qquad 
\text{and}\qquad
\|u_0\|_2^2\le \|u_0^*\|_2^2
\end{equation}
and by \cite[Proposition 2.4, Remark 2.5]{ABCT2}, we get
\[
0=P(u_0)\ge P(u_0^*).
\]
Hence
 there exists $t^*\in (0,1]$ such that  $v^*:= u_0^* (\cdot/t^*) \in \P$. Arguing as above
we deduce that 
\[
\A(u_0)=\A(u_0^*),
\]
namely
\begin{equation*}
0=\A(u_0)-\A(u_0^*)
=\|\n \phi_{3\omega}\|_2^2-\|\n \phi_{3\omega}^*\|_2^2
+3\omega(\|u_0^*\|_2^2-\|u_0\|_2^2).
\end{equation*}
This, together with \eqref{pippo}, implies that
\begin{equation*}
0=\|u_0^*\|_2^2-\|u_0\|_2^2
=2q(u_0)\irt \cg_{3\omega}\left(\phi_{3\omega}^*- \phi_{3\omega}\right)dx.
\end{equation*}
Hence 
\begin{equation*}
\irt \cg_{3\omega}\phi_{3\omega}^*\,dx
=\irt \cg_{3\omega} \phi_{3\omega}\,dx,
\end{equation*}
and, since $\cg_{3\omega}$ is radially symmetric and strictly decreasing, we conclude that
$\phi_{3\omega}=\phi_{3\omega}^*$ and so $u_0$ is radially symmetric, too. This completes the proof.
\end{proof}

\if0
Now using the polar form, we can write
$\phi_\l(x)= | \phi_\l(x) | e^{i \eta(x)}$.
Then a direct calculation shows that
\[
|\nabla \phi_\l |^2= \big| \nabla |\phi_\lambda| \big|^2
+|\phi_\l |^2 | \nabla \eta |^2,
\]
yielding that $\nabla \eta \equiv 0$ on
$\{ x \in \R^3 \mid \phi_\l(x) \ne 0 \}$.
from \ef{eq:5.8}.
This implies that $\phi_\l(x)= e^{i \theta} | \phi_\l(x)|$ for some $\theta \in \R$
and hence $\phi_\l$ can be assumed to be real and non-negative up to phase shift.
Moreover since $\phi_\l \ge 0$, $q(u_0)>0$ and $\gl>0$,
it follows that $u_0>0$ on $\R^3$.

Finally we prove that $u_0$ is radially symmetric.
As in the proof of Proposition \ref{prop:5.4},
let us define $u_0^*= \phi_\l^* +q(u_0) \gl$.
If $\mathcal{L} \left( \{ x \in \R^3 \mid \phi_\l^*(x) \ne \phi_\l (x) \} \right)>0$,
we are able to apply the equality case of the rearrangement inequality
(\cite[Proposition 2.4]{ABCT2}) to obtain
\[
\int_{\R^3} G_1(u_0) \,d x < \int_{\mathbb{R}^3} G_1(u_0^*) \,d x.
\]
Repeating the above argument, 
one finds that $u_0^*( \cdot/t^*) \in \P$ for some $t^* \in (0,1)$
and $I(u_0) > I (u_0^*( \cdot/t^*))$,
which is a contradiction.
Thus we may assume that $\phi_\l$ is radially symmetric
and so is $u_0$.
This completes the proof. \fi

Now Theorem \ref{thm:1.3} follows by Propositions \ref{prop:5.4} and \ref{prop:5.5}.
Finally, we establish the minimax characterization of the ground state energy. 
For this purpose, we recall
\[
\begin{aligned}
\sigma &= \inf _{\gamma \in \Gamma} \max_{t \in[0, 1]} I\big( \gamma(t) \big), \\
\Gamma &= \left\{ \gamma \in C\left( [0, 1], \Hat \right) \mid 
\gamma(0)=0, \ I \big( \gamma(1) \big) < 0 \right\}.
\end{aligned}
\]
By \cite[Lemma 5.1]{PW3}, under \eqref{g1}-\eqref{g4},
we know that $\Gamma \ne \emptyset$ and $\sigma>0$.

\begin{proposition} \label{prop:4.8}
Assume \eqref{g1}-\eqref{g5} and suppose that $\alpha>0$. 
Then it holds that
\[
\sigma =m,
\]
namely the mountain pass level coincides with the ground state energy level. 
\end{proposition}

\begin{proof}
We argue as in \cite{JT} and divide the proof into two steps.

\textbf{Step 1}: $\sigma  \leq m$.

\noindent
Let $u_0 \in \Hat $ be any ground state solution of \ef{eq} and consider 
$f_0(t) := I \big( u_{0}(\cdot / t) \big)$ for $t >0$. 
Then by Lemma \ref{lem:5.3}, it follows that 
$\dis \max_{ t \ge 0} f_{0}(t) = f_{0}(1)$ and $f_{0}(t_0)<0$ for sufficiently large $t_{0}>1$.
Thus letting $\sigma_{0}(t):=u_{0}\left(\cdot /(tt_{0})\right)$, 
one has $\gamma_0 \in \Gamma$ and 
\[
\sigma \leq \max_{t \in [0,1]} I\big(\gamma_{0}(t)\big)=I(u_{0})=m .
\]

\textbf{Step 2}: $m \leq \sigma$.

\noindent
First by Lemma \ref{lem:2.4}, we know that
\[
P(u)-3 I(u) = - \A(u)- \frac{\alpha}{2}|q(u)|^{2}<0 \quad 
\text{for all} \ u \in \Hat \setminus \{ 0 \}.
\]
We choose $\tilde{\gamma} \in \Gamma$ arbitrarily. 
By the contraposition of \ef{A>C}, one finds that
\[
\A(u)< \frac{1}{\sqrt{2 C'}} \quad \Rightarrow \quad P(u)>0,
\]
and hence $P\big( \tilde{\gamma}(t) \big) > 0 $ for $t \sim 0$.
Moreover it holds that
\[
P\big( \tilde{\gamma}(1) \big) < 3 I \big( \tilde{\gamma}(1) \big) < 0,
\]
from which there exists a unique $\tilde{t} \in (0,1)$ such that 
$P \big( \tilde{\gamma}(\tilde{t}) \big) = 0$.
This implies that $\tilde{\gamma}([0,1]) \cap \P \ne \emptyset$. 
Thus by Lemma \ref{lem:5.2}, we deduce that
\[
\max_{t \in [0,1]} I \big( \tilde{\gamma}(t) \big) 
\geq I \big( \tilde{\gamma}(\tilde{t}) \big) \geq b=m.
\]
Since $\tilde{\gamma}$ is arbitrary, we conclude that $\sigma \ge m$.
\end{proof}

\section{Discussion on the 2D problem}

In this section, we discuss on \ef{eq} when $N=2$.
In \cite{PW3}, it was shown that the Pohozaev identity is given as
\[
0=-\lambda \| \gl \|_{2}^{2} | q(u)|^{2} - 2 \int_{\mathbb{R}^{2}} G(u) \,d x = P(u).
\]
Since $\lambda \| \gl\|_{2}^{2}=\frac{1}{4 \pi}$ (\cite{ABCT2}), it follows that
\[
\begin{aligned}
I(u) & =\frac{1}{2} \A(u)+\frac{\alpha}{2}|q(u)|^{2}-\int_{\mathbb{R}^{2}} G(u) \,d x \\
& =\frac{1}{2} \A(u)+\frac{\alpha}{2}|q(u)|^{2}+\frac{1}{8 \pi}|q(u)|^{2} \quad 
\text { for any } u \in H^1_{\alpha}(\mathbb{R}^{2}) \text { with } P(u)=0.
\end{aligned}
\]
At first glance, this may appear similar to 3D problem. 
However, in the two-dimensional case, 
there is a crucial difference from three-dimensional case.

In fact, we frequently used the fact that the quadratic form $\A$ is positive definite.
But the proof of Lemma \ref{lem:2.4} heavily relies on the property
$\xi_{\lambda}=\frac{\sqrt{\l}}{4 \pi}$ if $N=3$, 
which enables us to establish that
$-\lambda \| u \|_2^2 + \xi_{\lambda}|q(u)|^{2} >0$ by choosing 
$\lambda = \lambda_u $ in \ef{eq:lu}.

When $N=2$, it is known that
\[
\xi_{\lambda}=\frac{1}{2 \pi}\left(\log \left(\frac{\sqrt{\l}}{2}\right)+\gamma\right) 
\text { for } \lambda>0,
\]
see \cite{ABCT2}. Particularly $\xi_{\lambda}$ is negative if $\lambda \sim 0$.
If we choose $\lambda_{u}=\frac{|q(u)|^{2}}{8 \pi \| u \|_2^2}$ as in \cite{ABCT2}, 
we find that 
\[
\begin{aligned}
-\lambda \| u \|_2^2 + \xi_{\l_u} |q(u)|^2 + \frac{1}{4\pi} |q(u)|^2  
&= \left( \xi_{\lambda_{u}}+\frac{1}{8\pi}\right) | q(u)|^{2} \\
&= \left( \frac{1}{4 \pi} \log \left(\frac{|q(u)|^{2}}{8 \pi \| u \|_{2}^{2}}\right)
+\frac{\gamma-\log 2}{2 \pi}+\frac{1}{8 \pi}\right) |q(u)|^{2}.
\end{aligned}
\]
The right hand side becomes negative if $\frac{|q(u)|^{2}}{\| u\|_{2}^{2}} \ll 1$,
yielding that we cannot argue as in the case $N=3$.
For the moment, we have not established
the existence of a nontrivial solution and a ground state solution of \ef{eq}
for general nonlinearities in 2D.

\subsection*{Acknowledgment}
The first author is member of GNAMPA-INdAM and is supported by GNAMPA-INdAM Project 2026 (CUP E53C25002010001) 
and also by the Italian Ministry of University and Research under the Program Department of Excellence L. 232/2016 (CUP D93C23000100001).
The second author is supported by 
JSPS KAKENHI Grant Number JP24K06804.

This work has been partially carried out during a stay A.P. in Kyoto. 
He would like to express his deep gratitude to the 
Department of Mathematics of the Faculty of Science, Kyoto Sangyo University, 
for the support and warm hospitality. 

\section*{Conflict of interest}
The authors declare that they have no known competing financial interests 
or personal relationships that could have appeared to influence the work reported 
in this article.

\section*{Data availability statement}
No data were used for the research described in the article.

\section*{Use of AI tools declaration}
The authors used Artificial Intelligence (AI) tools, principally ChatGPT (OpenAI), for brainstorming and manuscript editing. 
The authors independently worked and verified all theorem statements, proofs, calculations, constants, citations,
and final prose, and take full responsibility for the contents of the paper.

\end{document}